# A unification of models related to the chain ladder

Greg Taylor*

## Abstract

The Chain Ladder is a widely used loss reserving model. Closely related to it, and also widely used, are the Bornhuetter-Ferguson and Cape Cod models. However, the theoretical linkages between these are scant. The present paper constructs a super-model defined by three parameters, whereby each selection of this parameter set generates a derivative model. The above-mentioned models all emerge as derivatives, as do some other models from the literature, and yet others that do not appear in the literature but are of interest.

*Correspondence to: Greg Taylor, School of Risk and Actuarial Studies, Business School, University of New South Wales, Kensington NSW, Australia. E-mail: Gregory.taylor@unsw.edu.au

## 1. Introduction

### 1.1. Background

The **chain ladder (CL)** stands at the centre of conventional loss reserving, with a heritage stretching back at least to Tarbell (1934). However, it is possessed of the unfortunate property that, for any given accident period, it generates a loss reserve proportional to the claim cost observed to date.

It has been recognized since early days that this can induce unwanted volatility in the forecast loss reserves, and various devices have been created to mitigate this. Chief among these are the **Bornhuetter-Ferguson (BF)** (Bornhuetter and Ferguson, 1972) and **Cape Cod (CC)** (Bühlmann, 1983) models. These are well known and widely used in practice, and described in most standard texts (e.g. Taylor 1985, 2000; Wüthrich and Merz, 2008).

A different version of the CC model was developed by Gluck (1997), a version that he called the **Generalized Cape Cod** model. For reasons that will become apparent in Section 3.4, this will be referred to here as the **Gluck Generalized Cape Cod (GGCC)** model.

These models, with the exception of Gluck, were originally introduced as mere deterministic algorithms without rigorous justification. Only later were stochastic foundations added. The CL model was first placed on a stochastic footing by Hachemeister and Stanard (1975). Renshaw (1989) showed that the CL could be represented as a Generalized Linear Model and Mack (1993) gave a different stochastic form of the CL.

England and Verrall (2002) gave a rigorous foundation to the BF model. They defined a Bayesian model in which the CL was subjected to a prior distribution on the CL row sums. This produced a form of credibility model for the loss reserve, and the BF emerged as a limiting case. The CC model was given a stochastic basis by Saluz (2015) and an alternative by Taylor (2019).

## 1.2. Purpose and layout of the paper

Despite all the valuable developments described in Section 1.1, the different models mentioned there have remained largely disconnected. The purpose here is to remedy this by introducing a super-model which, with appropriate selection of its parameters, will reduce to any one of the models under consideration.

The layout employed for this journey is as follows. Section 2 establishes fundamentals and notation. Section 3 gives a formal description of each of the models. Sections 4,5 and 6 review the theory required for the exercise, specifically credibility (Section 4), state-space-ARIMA models (Section 5) and state-space-ARMA models (Section 6). Section 7 defines the required super-model and then shows that each of the models of Section 3 (and some others) can be identified as a special case. Sections 8 and 9 provide some concluding remarks.

# 2. Mathematical framework and notation

Consider the conventional claim array $\mathcal{A}^{inc}$, in which rows represent accident periods and columns development periods. It will be assumed that the array consists of $I$ rows, numbered $i = 1,2, \ldots, I$, and $I$ columns, numbered $j = 0,1, \ldots, I - 1$. Each combination $(i, j)$ will be referred to as a **cell**, and each cell will contain a non-negative (sometimes strictly positive) stochastic observation $Y_{ij}$. Specification of the nature of these observations is unnecessary for present purposes.

It will be useful to define a cumulative version of the array $\mathcal{A}^{cum}$ in which $Y_{ij}$ is replaced by $X_{ij}$, defined as

$$X_{ij} = \sum_{k=0}^{j} Y_{ik}. \tag{2.1}$$

Real (as opposed to development) time advances from one diagonal to the next. That is, all observations subject to $i + j = const.$ belong to the same epoch in real time. These epochs will be referred to as calendar periods, and will be labelled by $t(= i + j) = 1,2, \ldots 2I - 1$.

It is supposed that the first $I$ calendar periods of array $\mathcal{A}^{inc}$ have been observed. This is the upper triangle of observations $\mathcal{U} = \{Y_{ij}, i = 1, \ldots, I, j = 0, \ldots, I - i\}$. The task is to forecast the lower triangle $\mathcal{L} = \{Y_{ij}, i = 2, \ldots, I, j = I - i + 1, \ldots, I - 1\}$ on the basis of $\mathcal{U}$.

Quantities of major interest in respect of accident period $i$ are the **ultimate claim cost** $X_{i,I-1}$, and the **loss reserve** at the end of calendar period $I$, $R_i = X_{i,I-1} - X_{i,I-i}$.

To each row $i$ of the array will be attached a deterministic measure of exposure, denoted $E_i$. This is used to define two further arrays of observations:

$$C_{ij} = \frac{Y_{ij}}{E_i}, \tag{2.2}$$

$$D_{ij} = \frac{X_{ij}}{E_i} = \sum_{k=0}^{j} C_{ik}. \tag{2.3}$$

Here, $E_i$ acts as a volume measure, and so $C_{ij}, D_{ij}$ are versions of $Y_{ij}, X_{ij}$ that have been standardized for volume.

# 3. Models related to the chain ladder

## 3.1. Chain ladder itself

The BF and CC models are extensions of the CL, and so the latter is defined first. The CL model has two distinct versions, namely the **Mack CL** (Mack, 1993) and the **cross-classified CL** (Verrall, 1991). The present paper will assume the latter throughout and, henceforth, all references to the CL implicitly refer to the cross-classified CL. This is defined by the following conditions.

**Model 3.1 (chain ladder).** Assume that (CL1) The $C_{ij}$, defined by (2.2), are mutually stochastically independent.

(CL2) $C_{ij} \sim EDF(\theta_{ij}, \phi_{ij}, b)$ for some pre-determined $\phi_{ij}$ and $b$.

(CL3) $E[C_{ij}] = \alpha_i \beta_j$ for parameters $\alpha_i > 0, \beta_j \geq 0$, subject to $\sum_{j=0}^{I-1} \beta_j = 1$. ■

It is useful to define

$$\gamma_j = \sum_{k=0}^{j} \beta_k , \tag{3.1}$$

And it may be noted that

$$\gamma_{I-1} = 1. \tag{3.2}$$

The application of the CL consists of estimating the parameters $\alpha_i, \beta_j$ by data-dependent quantities $\hat{\alpha}_i, \hat{\beta}_j$, and then forecasting the contents of each future cell $C_{ij}, i = 2, \ldots, I, j = I - i + 1, \ldots, I$ with the quantity $\hat{C}_{ij}^{CL} = \hat{\alpha}_i \hat{\beta}_j$. Details of the estimators can be found in Wüthrich and Merz (2008, Section 6.4).

Once forecasts $\hat{C}_{ij}^{CL}$ have been obtained, further forecasts $\hat{D}_{ij}^{CL}$ are obtained in the obvious way, and then $\hat{Y}_{ij}^{CL} = E_i \hat{C}_{ij}^{CL}, \hat{X}_{ij}^{CL} = E_i \hat{D}_{ij}^{CL}$. Finally, the loss reserve is estimated by

$$\hat{R}_i^{CL} = \hat{X}_{i,I-1}^{CL} - X_{i,I-i}. \tag{3.3}$$

Equivalently,

$$\hat{R}_i^{CL} = \left( X_{i,I-i} + E_i \sum_{k=I-i+1}^{I-1} \hat{\alpha}_i \hat{\beta}_k \right) - X_{i,I-i} = E_i \hat{\alpha}_i \left( 1 - \hat{\gamma}_{I-i} \right). \tag{3.4}$$

## 3.2. Bornhuetter-Ferguson

Commence by noting that, by Assumption (CL3),

$$D_{i,I-1} = \sum_{k=0}^{I-1} \alpha_i \beta_k = \alpha_i , \tag{3.5}$$

which means that $\alpha_i$ is the expected total claim cost per unit exposure for accident period $i$.

This quantity is, of course, unknown, but suppose that there is some “prior expectation” of it, denoted $\nu_i$. For example, $\nu_i$ might be based on the judgement of underwriters at the point of underwriting.

Then the estimated loss reserve, based on the assumption that this judgement is accurate for the outstanding portion of accident period $i$ is

$$\hat{R}_i^{BF} = E_i \nu_i \left( 1 - \hat{\gamma}_{I-i} \right), \tag{3.6}$$

where the CL estimator $\hat{\alpha}_i$ in (3.4) has been replaced by the prior expectation $\nu_i$. The estimator $\hat{\gamma}_{I-i}$ is still obtained from the CL.

This is the BF model (Bornhuetter and Ferguson, 1972). Gluck (1997) considers forecasts that are intermediate between CL and BF, e.g.

$$\hat{R}_i = z_i \hat{R}_i^{CL} + (1 - z_i)\hat{R}_i^{BF} = E_i[z_i \hat{\alpha}_i + (1 - z_i)\nu_i](1 - \hat{\gamma}_{I-i}), \tag{3.7}$$

where $z_i$ is a quantity subject to $0 \leq z_i \leq 1$.

Here, $z_i$ acts as a **credibility factor**, assigning a weight to the data-driven estimate of loss reserve $\hat{R}_i^{CL}$. The subject of credibility will be discussed further in Section 4.

## 3.3. Cape Cod

The CC model is generally attributed to an unpublished paper of Bühlmann (1983). A derivation of it was given by Straub (1988, p.106-108). It is obtained by setting $\alpha_i = \alpha$ in the chain ladder. In technical terms, it is as follows

**Model 3.2 (Cape Cod).** Assume conditions (CL1) and (CL2), and also

(CC1) $E[C_{ij}] = \alpha\beta_j$ for parameters $\alpha > 0, \beta_j \geq 0$, subject to $\sum_{j=0}^{I-1} \beta_j = 1$. ■

The estimation and forecasting procedures are discussed in Saluz (2015, Section 2) and Taylor (2019, Section 3). First, one proceeds just as for the CL, calculating estimates $\hat{\alpha}_i, \hat{\beta}_j$, i.e. with separate $\hat{\alpha}_i$ for different accident periods. These are then used to form an estimate $\alpha$ of $\hat{\alpha}$, thus

$$\hat{\alpha} = \sum_{i=1}^{I} w_i \hat{\alpha}_i , \tag{3.8}$$

where the $w_i$ form a set of weights, and therefore

$$\sum_{i=1}^{I} w_i = 1 . \tag{3.9}$$

One possibility is to set all weights equal so that

$$w_i = 1/I , \tag{3.10}$$

and (3.8) becomes

$$\hat{\alpha} = \frac{1}{I} \sum_{i=1}^{I} \hat{\alpha}_i , \tag{3.11}$$

the simple average of the $\hat{\alpha}_i$.

Suppose that $\sigma_i^2 = Var[\hat{\alpha}_i]$ and that this quantity varies with $i$. One may wish to recognize this by assigning weights $w_i$ that vary inversely with $\sigma_i^2$ in (3.8). This will be discussed in Section 7.2.4.

Forecasting is essentially as for the CL, except that now $\hat{C}_{ij}^{CL}$ is replaced by $\hat{C}_{ij}^{CC} = \hat{\alpha}\hat{\beta}_j$. Other forecast quantities are similarly replaced and, in particular, (3.3) is replaced by

$$\hat{R}_i^{CC} = \hat{X}_{i,I-1}^{CC} - X_{i,I-i} = E_i\hat{\alpha}\left(1 - \hat{\gamma}_{I-i}\right). \tag{3.12}$$

In much of the literature, the weights $w_i$ are selected subjectively, on the basis of practical arguments, but Saluz (2015) and Taylor (2019) specify stochastic models from which the CC algorithm results.

Saluz uses a model very similar to the CL but subject to Assumption (CC1) and a further assumption on the parametric form of $Var[C_{ij}]$. Taylor, on the other hand, uses a double Generalized Linear Model (GLM), in which the CC model is embedded, and residuals of that model are described by a second GLM. The weights emerge as functions of the model parameters.

## 3.4. Generalized Cape Cod

The term “Generalized Cape Cod” appears to have been first used by Gluck (1997), applied to a model that was essentially the same as the CL, i.e. no longer with the restriction $\alpha_i = \alpha$, but where the estimates $\hat{\alpha}_i$ are subject to smoothing.

The smoothing formula is parallel to (3.8) and (3.9), but with a separate formula to produce each smoothed $\hat{\alpha}_i$, thus:

$$\tilde{\alpha}_i = \sum_{k=1}^{I} w_{ik}\hat{\alpha}_k \, , i = 1, \ldots, I, \tag{3.13}$$

where

$$\sum_{k=1}^{I} w_{ik} = 1, i = 1, \ldots I. \tag{3.14}$$

This will be referred to as the **Generalized Cape Cod (GCC)** model. It is formulated as if (CL1) to (CL3) hold, and then (3.13) and (3.14) are imposed. Note the “as if” form of statement is adopted in recognition of the fact that the estimates $\hat{\alpha}_i$ to which the assumptions lead are over-ridden by the $\tilde{\alpha}_i$.

On the basis of specific assumptions on the evolution of the $\hat{\alpha}_k$ over time, Gluck derived the special case

$$w_{ik} \propto \lambda^{|i-k|}, 0 < \lambda < 1. \tag{3.15}$$

This will be referred to as the **Gluck Generalized Cape Cod (GGCC)** estimator, and will be further addressed in Section 7.2.3.

Richman and Wüthrich (2026) pointed out that the CL and CC are limiting cases of the GGCC subject to (3.15), with CL (respectively CC) being approached as $\lambda \downarrow 0$ (respectively $\uparrow 1$).

# 4. Credibility theory

Credibility estimators are linear Bayes estimators. They are exact for certain families of distributions (Jewell, 1974, 1975), including Gaussian. They form two families: those that are **affine** in observations, and those that are **linear**. The usual terminology of credibility theory refers to these as **inhomogeneous** and **homogeneous** estimators respectively.

In general, the observations, and the estimands may be multi-dimensional. However, the following development calls for only the uni-dimensional case.

## 4.1. Affine estimator

Consider the following framework.

**Model 4.1.** Let $y_i, i = 1, \ldots, I$ be scalar observations, sampled independently from distributions $F_i$ that are determined by latent parameters $\theta_i$, also sampled independently from other distributions $U_i$, and subject to the following conditions:

$$E[y_i|\theta_i] = \mu(\theta_i), \tag{4.1}$$

$$Var[y_i|\theta_i] = \sigma^2(\theta_i), \tag{4.2}$$

$$E[\mu(\theta_i)] = \nu_i, \tag{4.3}$$

$$Var[\mu(\theta_i)] = \tau_i^2, \tag{4.4}$$

where the expectation and variance are taken over $F_i$ in (4.1) and (4.2), and over $U_i$ in (4.3) and (4.4). ■

For brevity, $\mu(\theta_i), \sigma^2(\theta_i)$ will be written as just $\mu_i, \sigma_i^2$

Let $y$ denote the vector $(y_1, \ldots, y_I)$. The objective is to find the **minimum mean square error (MMSE)** estimator of $\mu(\theta_i)|y$ among affine estimators.

The required estimator was first formulated by Bühlmann (1967) as

$$\hat{\mu}_i^{aff} = (1 - z_i)\nu_i + z_i y_i , \tag{4.5}$$

where $z_i$ is the credibility factor

$$z_i = \frac{1}{1 + \kappa_i} \tag{4.6}$$

with

$$\kappa_i = \frac{\sigma_i^2}{\tau_i^2} . \tag{4.7}$$

One may note here that each of the $I$ estimates is based on just a single observation. The other $I - 1$ observations provide no useful information for this estimate.

It was noted at the start of this section that credibility formulas of this type are exact for certain families of distributions, i.e. $\hat{\mu}_i^{aff}$ is exactly equal to the posterior mean $E[\mu_i|y_i]$. The families are those in which $U_i, F_i$ form a natural conjugate pair. As noted earlier, this includes the case in which both are Gaussian.

## 4.2. Linear estimator

Evidently, the estimator (4.5) requires knowledge of the prior mean $\nu_i$. In the absence of any prior knowledge, this also requires estimation from the data. This requires a slightly less general model, as follows.

**Model 4.2.** Let $y_i, i = 1, \ldots, I$ be scalar observations, sampled independently from distributions $F_i$ that are determined by latent parameters $\theta_i$, also sampled independently from another distribution $U$. The parameters $\mu(\theta_i), \sigma^2(\theta_i)$ continue to have the same meaning as in (4.1) and (4.2), but the following additional parameters are defined:

$$E[\sigma^2(\theta_i)] = \sigma^2, \tag{4.8}$$

$$Var[\mu(\theta_i)] = \tau^2, \tag{4.9}$$

where the expectation and variance are taken over $U$ in (4.8) and (4.9). ■

Note that, in this case (in contrast with Model 4.1), the latent parameters $\theta_i$ are all sampled from a common distribution $U$. Something of this sort is necessary if the observations $y_j, j = 1, \ldots, i-1, i+1, \ldots, I$ are to provide any collateral information on $y_i$.

Once again, the objective is to find the minimum mean square error (MMSE) estimator of $\mu(\theta_i)|y$, this time among linear estimators. This problem was addressed by Bühlmann and Straub (1970), who produced the following MMSE estimator:

$$\hat{\mu}_i^{lin} = (1 - z)\bar{y} + z y_i , \tag{4.10}$$

where $z$ is the credibility factor

$$z = \frac{1}{1 + \kappa} \tag{4.11}$$

with

$$\kappa = \frac{\sigma^2}{\tau^2} . \tag{4.12}$$

and $\bar{y}$ the mean

$$\bar{y} = \frac{\sum_{i=1}^{I} y_i}{I} .$$

(4.13)

# 5. State-space-ARIMA models

## 5.1. General framework

A general framework in which to discuss kernel smoothing is given by Durbin and Koopman (1997). This invokes the state space form of model that underlies the Kalman filter. It involves a time series

$$y_i = Z_i\mu_i + \varepsilon_i, \varepsilon_i \sim (0, H_i), i = 1, \dots, I, \tag{5.1}$$

$$\mu_i = T_i\mu_{i-1} + S_i\eta_i, \eta_i \sim (0, Q_i), i = 2, \dots, I, \tag{5.2}$$

where $y_i, \mu_i, \varepsilon_i, \eta_i$ are vectors and $Z_i, H_i, T_i, S_i, Q_i$ are matrices of conformable dimensions. Further, the two sequences of error terms are serially independent, and independent of each other.

In this framework, $y_i$ is an observation, whose mean is defined in terms of a parameter vector $\mu_i$ that evolves over time in vector auto-regressive fashion. Equation (5.1) is called the **observation (or measurement) equation** and (5.2) the **state (or transition or system) equation**.

This is a useful starting point for the discussion that follows, but the full generality of (5.1) and (5.2) will not be required. Instead, the interest henceforth will be focused on the special case of scalar observable

$$y_i = \mu_i + \varepsilon_i, \varepsilon_i \sim N(0, \sigma^2), i = 1, \dots, I, \tag{5.3}$$

with $\mu_i$ evolving over time according to the ARIMA$(p, d, q)$ model

$$\delta^d\mu_i = \sum_{k=1}^{p} \varphi_k \, \delta^d\mu_{i-k} + \sum_{k=0}^{q} \theta_k \, \eta_{i-k}, \eta_i \sim N(0, \sigma^2/\kappa), i = d + 1 + max(p, q), \dots, I, \tag{5.4}$$

where $\delta$ denotes the difference operator for which $\delta\mu_i = \mu_i - \mu_{i-1}$ and $\varphi_k, \theta_k$ are fixed coefficients with, conventionally, $\theta_0 = 1$. All error terms $\varepsilon_i, \eta_i$ are independent. Note the assumption of Gaussian noise terms.

It is noted, for future reference, that ARIMA$(p, 0, q)$ is an ARMA series, denoted ARMA$(p, q)$.

A conveniently brief form of (5.4) is

$$\varphi(L)(1 - L)^d\mu_i = \theta(L)\eta_i , \tag{5.5}$$

where $L$ denotes the lag operator for which $L\mu_i = \mu_{i-1}$, and $\varphi(L), \theta(L)$ denote the operators

$$\varphi(L) = 1 - \sum_{k=1}^{p} \varphi_k \, L^k, \tag{5.6}$$

$$\theta(L) = \sum_{k=0}^{q} \theta_k L^k. \tag{5.7}$$

For brevity, write

$$\varphi^*(L) = \varphi(L)(1 - L)^d, \tag{5.8}$$

so that (5.5) becomes

$$\varphi^*(L)\mu_i = \theta(L)\eta_i . \tag{5.9}$$

An ARIMA model will be called **minimal** if $\varphi^*(L), \theta(L)$ are co-prime, i.e. include no common factor. A non-minimal model can easily be reduced to minimal if $\varphi^*(L), \theta(L)$ are both divided through by all common factors.

## 5.2. Kernel estimation

A **kernel estimator** for $\mu_i$ in a time series of form (5.3) is defined to take the form

$$\hat{\mu}_i = \sum_k w_k y_{i+k}, \tag{5.10}$$

for some suitable range of $k$, and where the $w_k$ are a set of weights such that

$$\sum_k w_k = 1. \tag{5.11}$$

Maravall (1988) derives the **minimum mean square error (MMSE)** estimator of $\mu_i$ in a system that is a generalization of (5.3) and (5.4), and in the case where the sequence of observations $y_i$ is infinite in both directions. It is found to be the kernel estimator defined as follows.

It is possible to express the variates in (5.3) in the form:

$$\varphi_s^*(L)\mu_i = \theta_s(L)b_i , \tag{5.12}$$

$$\varphi_n^*(L)\varepsilon_i = \theta_n(L)c_i , \tag{5.13}$$

where $b_i, c_i$ are new independent zero-centred Gaussian variates. Further, denote $Var[b_i]$ by $\sigma_b^2$ and $Var[c_i]$ by $\sigma_c^2$. Note that it is here that Maravall’s greater generality occurs. He allows the noise component to follow an ARIMA series, whereas the noise innovations in (5.3) are simply independent white noise drawings.

It is then possible to express the observable time series in the form

$$\varphi_y^*(L)y_i = \theta_y(L)a_i , \tag{5.14}$$

for a new series $\{a_i\}$, where

$$\varphi_y^*(L) = \varphi_s^*(L)\varphi_n^*(L) , \tag{5.15}$$

and the operator $\theta(L)$ is a polynomial in $L$ with unit constant term, that follows from

$$\theta_y(L)a_i = \varphi_n^*(L)\theta_s(L)b_i + \varphi_s^*(L)\theta_n(L)c_i , \tag{5.16}$$

derivable from (5.3) and (5.12) to (5.16).

The new entities, $\theta_y(L)$ and $a_i$, are identified by equating autocovariances on left and right of (5.16), provided that all zeros of $\theta_y(L)$ lie outside the unit circle. For this purpose, define $\bar{\psi}(L) = \psi(L^{-1})$ for any polynomial operator $\psi(L)$, and Maravall then gives the equation of auto-covariances as

$$\theta_y\bar{\theta}_y\sigma_a^2 = \varphi_n^*\bar{\varphi}_n^*\theta_s\bar{\theta}_s\sigma_b^2 + \varphi_s^*\bar{\varphi}_s^*\theta_n\bar{\theta}_n\sigma_c^2 , \tag{5.17}$$

where $\sigma_a^2$ denotes the variance of $a_i$ and the argument $L$ is temporarily omitted for brevity.

This is a polynomial equation in $L$, and its solution identifies $\sigma_a^2$ and $\theta_y(L)$. Then the MMSE kernel estimate is stated by Maravall to be

$$\hat{\mu}_i = w(L)y_i , \tag{5.18}$$

with two-sided kernel, known as the **Whittle filter**,

$$w(L) = \frac{\sigma_b^2}{\sigma_a^2}\frac{\varphi_n^*\bar{\varphi}_n^*\theta_s\bar{\theta}_s}{\theta_y\bar{\theta}_y} . \tag{5.19}$$

Substitution of (5.17) in (5.19) yields

$$w(L) = \sigma_b^2\frac{\varphi_n^*\bar{\varphi}_n^*\theta_s\bar{\theta}_s}{\varphi_n^*\bar{\varphi}_n^*\theta_s\bar{\theta}_s\sigma_b^2 + \varphi_s^*\bar{\varphi}_s^*\theta_n\bar{\theta}_n\sigma_c^2} = \frac{\varphi_n^*\bar{\varphi}_n^*\theta_s\bar{\theta}_s}{\varphi_n^*\bar{\varphi}_n^*\theta_s\bar{\theta}_s + \kappa\varphi_s^*\bar{\varphi}_s^*\theta_n\bar{\theta}_n} , \tag{5.20}$$

where $\kappa = \sigma_c^2/\sigma_b^2$ , which can be recognized as the same $\kappa$ as appears in (5.4).

As already mentioned above, Maravall’s argument is more general than required by the simple model (5.3). When (5.3) is expressed in the form (5.13), it is seen that $\varphi_n^*(L) = \theta_n(L) = 1$, and (5.17) and (5.21) reduce to

$$\theta_y\bar{\theta}_y\sigma_a^2 = \theta_s\bar{\theta}_s\sigma_b^2 + \varphi_s^*\bar{\varphi}_s^*\sigma_c^2 , \tag{5.21}$$

and

$$w(L) = \frac{\theta_s\bar{\theta}_s}{\theta_s\bar{\theta}_s + \kappa\varphi_s^*\bar{\varphi}_s^*} . \tag{5.22}$$

respectively.

## 5.3. Properties of the filter

### 5.3.1. Degree of θ

Recall the system described by (5.3) and (5.5), and multiply the former of these by $\varphi(L)(1-L)^d$, to obtain

$$\varphi(L)(1-L)^d y_i = \varphi(L)(1-L)^d(\mu_i + \varepsilon_i) = \varphi(L)(1-L)^d \varepsilon_i + \theta(L)\eta_i , \tag{5.23}$$

This leads to the following result.

**Proposition 5.1.** Consider the system described by (5.3) and (5.4), and assume that:

(a) the ARIMA series in (5.4) is minimal;
(b) all zeros of $\varphi(L), \theta(L)$ lie outside the unit circle.

Then $y_i$ follows an ARIMA$(p, d, q^\dagger)$ series, where.

$$q^\dagger \leq max(p + d, q). \tag{5.24}$$

A sufficient condition for equality to hold in (5.24) is that $p + d \neq q$. ■

The inequality arises in (5.24) because, in rare cases, the addition of the two MA series on the right side of (5.23) can lead to cancellation of one or more terms of the higher-degree polynomial. This is discussed by Granger and Morris (1976, (2.2) and subsequent discussion). They also demonstrate the validity of the final statement of the proposition for MA series. It is easily extended to ARMA and ARIMA series.

### 5.3.2. Structure of $\theta\bar{\theta}$

As stated in Section 5.2, $\theta(L)$ is a polynomial with unit constant term. Its degree is determined by Proposition 5.1 but, for the moment, simply denote it by $v$, and so the degree of $\theta(L)\bar{\theta}(L)$. This quantity is symmetric in $L, L^{-1}$, and so its zeros occur in reciprocal pairs.

Hence, $\theta(L)\bar{\theta}(L)$ it may be factorized:

$$\theta(L)\bar{\theta}(L) = \prod_{r=1}^{v} \left( \frac{\pi_r - L}{\pi_r} \; \frac{\pi_r - L^{-1}}{\pi_r} \right) = \prod_{r=1}^{v} (1 - {\pi_r}^{-1}L)(1 - {\pi_r}^{-1}L^{-1}) , \tag{5.25}$$

where $\pi_r, \pi_r^{-1}, r = 1, \ldots, v$ are the zeros of $\theta(L)\bar{\theta}(L)$. These zeros may be real or complex.

Then,

$$\frac{1}{\theta(L)\bar{\theta}(L)} = \prod_{r=1}^{v} [(1 - {\pi_r}^{-1}L)(1 - {\pi_r}^{-1}L^{-1})]^{-1}. \tag{5.26}$$

Note that it can be deduced from (5.3) and (5.13) that $\varphi_n^*(L) = \theta_n(L) = 1$. This, taken with Appendix A.1, establishes the following result.

**Proposition 5.2.** Assume that none of the zeros $\pi_r, \pi_r^{-1}, r = 1, \ldots, v$ are repeated and, without loss of generality, select $|\pi_r| > 1, r = 1, \ldots, v$. Suppose also that $d \geq 1$ in the ARIMA$(p, d, q)$ model followed by $\mu_i$ in (5.4).

It then follows from Appendix A.1 that

$$\frac{1}{\theta(L)\bar{\theta}(L)} = \left( \prod_{r=1}^{v} \frac{1}{(1 - \pi_r^{-2})} \right) \prod_{r=1}^{v} \left( \sum_{m=-\infty}^{\infty} \pi_r^{-|m|} L^m \right). \tag{5.27}$$

and, from (5.19), recognizing again that $\varphi_n^* = \bar{\varphi}_n^* = 1$,

$$w(L) = \frac{\sigma_b^2}{\sigma_a^2} \left( \prod_{r=1}^{v} \frac{1}{(1 - \pi_r^{-2})} \right) \left\{ \theta_s(L)\bar{\theta}_s(L) \prod_{r=1}^{v} \left( \sum_{m=-\infty}^{\infty} \pi_r^{-|m|} L^m \right) \right\}, \tag{5.28}$$

or its alternative form, from (5.22),

$$w(L) = \frac{\theta_s \bar{\theta}_s}{\theta_s \bar{\theta}_s + \kappa \varphi_s^* \bar{\varphi}_s^*} \left( \prod_{r=1}^{v} \frac{1}{(1 - \pi_r^{-2})} \right) \left\{ \prod_{r=1}^{v} \left( \sum_{m=-\infty}^{\infty} \pi_r^{-|m|} L^m \right) \right\}. \tag{5.29}$$

■

**Remark 5.3.** The term in braces in (5.28) quarantines all terms dependent on $L$. The leading terms are constants. Hence the weight coefficients in $w(L)$ are fully determined by the braced term. ■

**Remark 5.4.** As mentioned above, some or all of the $\pi_r$ may be complex. These occur, of course, in conjugate pairs, in which case a pair $\pi_r, \pi_{r+1}$ take the form $|\pi_r|(\cos \zeta_r + i \sin \zeta_r)$ and $|\pi_r|(\cos \zeta_r - i \sin \zeta_r)$ for some $\zeta_r$. ■

**Remark 5.5.** Note the summations in (5.28). Each, taken individually, represents a kernel with weights whose absolute values decline geometrically with increasing distance between the estimand and the observations contributing to the kernel estimate. ■

**Remark 5.6.** The prohibition of repeated zeros is relatively innocuous. These zeros are functions of the system coefficients contained in $\varphi(L)$ and $\theta(L)$. Repeated zeros usually require very specific relations between these coefficients, and hence rarely occur in practice. In any event, the occurrence of repeated zeros changes the detailed form of (5.28) but has little effect on its general properties. ■

**Remark 5.7.** The requirement that $d \geq 1$ ensures that the weights of the Whittle filter sum to unity. The case $d = 0$ leads to an ARMA model, which will be the subject of Section 6. ■

## 5.4. Extreme cases of signal to noise

Recall the filter (5.22) and note that its parameter $\kappa$ varies over the range 0 to $\infty$. It is interesting to consider the two extremes.

**Case 1: $\boldsymbol{\kappa = 0}$.** (5.22) reduces to $w(L) = 1$. This is the identity mapping that sends $y_i$ to itself. In other words, the filter does nothing. This is understandable because $\kappa \to 0$ is consistent with $\sigma^2 \to 0$ in (5.4), in which case the signal $\mu_i$ can be read directly from the observation $y_i$. This means that the CL row sums are unaffected by the filter, which therefore maps the CL results to themselves. The CL is the limiting case of the model as $\kappa \to 0$. ■

**Case 2: $\boldsymbol{\kappa \to \infty}$.** Recall from (5.5) and (5.12) that $\varphi_s^*(L) = \varphi(L)(1 - L)^d$, whence $\varphi_s^*(1) = 0$ for $d \geq 1$, and so (5.22) yields $w(1) = 1$ for any finite $\kappa$. Since $w(1)$ represents the sum of the filter weights, this last result confirms that they sum to unity, and this continues to be the case as $\kappa \to \infty$.

By Assumption (b) of Proposition 5.1, $\varphi_s^*(L) \neq 0$ for $L \neq 1$ if $L$ lies on the unit circle, and hence $w(L) \to 0$ for all $L \neq 1, |L| = 1$. Recall that spectral decomposition of $w(L)$ on $|L| = 1$ is sufficient to determine all coefficients of its series expansion, and so it follows that all coefficients of the series expansion of $w(L)$ approach zero as $\kappa \to \infty$ (though their sum remains equal to unity). Thus, the Whittle filter becomes an extremely diffuse average over all data points.

In fact, one can deduce something of the form of this average, as set out in the result immediately following, whose proof appears in Appendix A.2.

**Proposition 5.8.** Let $y_{(m)}$ denote the finite data vector $(y_{-m}, \ldots, y_m)$ and $\mu_{(m)}$ the corresponding signal vector. Consider the finite-sample smoothing problem of estimating $\mu_{(m)}$ by its MMSE linear estimator under the model and assumptions of Proposition 5.1. As $\kappa \to \infty$, $w(L)$ approaches the filter that fits a polynomial of degree $d - 1$ to the series of all observations $y_{(m)}$. ■

**Remark 5.9.** The polynomial of degree $d - 1$ may change with $m$, but $w(L)$ always approaches the space of polynomials of degree $d - 1$. ■

# 6. State-space-ARMA models

## 6.1. Kernel estimation

If $d = 0$ in ARIMA$(p, d, q)$, the result is ARMA$(p, q)$. The model corresponding to (5.5) is

$$\varphi(L)\mu_i = \theta(L)\eta_i, \eta_i \sim N(\mu, \sigma^2/\kappa). \tag{6.1}$$

Note the possibly non-zero mean $\mu$, as a result of which

$$E[\mu_i] = \mu. \tag{6.2}$$

Consider a model described by (5.3) and (6.1). There is a fundamental difference between this model and the one described by (5.3) and (5.5), and discussed in Section 5. Suppose that $E[\mu_i] = \mu$. In (5.5), $E[\delta^d \mu_i] = 0$, and so the value of $\mu$ plays no part in the filter developed in Section 5.2.

Not so in the case of model (5.3) and (6.1). However, it is possible to define centred versions of $y_i$ and $\mu_i$ so that the noise terms in the new versions of both $y_i$ and $\mu_i$ have zero means. In fact, a more general form of $\mu_i$ than (6.1) is discussed below.

Hence consider the model

$$y_i = \mu_i + \varepsilon_i, \varepsilon_i \sim N(0, \sigma^2), i = 1, \ldots, I, \tag{6.3}$$

$$\varphi(L)\mu_i = \theta(L)\eta_i, \eta_i \sim N(\nu_i, \sigma^2/\kappa). \tag{6.4}$$

The assumptions made in Proposition 5.1 are retained, specifically:

(a) the ARMA series in (6.4) is minimal;
(b) all zeros of $\varphi(L), \theta(L)$ lie outside the unit circle.

Define

$$m_i = E[\mu_i] = E\left[\frac{\theta(L)}{\varphi(L)}\eta_i\right] = \frac{\theta(L)}{\varphi(L)}\nu_i, \tag{6.5}$$

and then the centred versions of $y_i, \mu_i$ and $\eta_i$:

$$\tilde{y}_i = y_i - m_i, \tag{6.6}$$

$$\tilde{\mu}_i = \mu_i - m_i. \tag{6.7}$$

$$\tilde{\eta}_i = \eta_i - \nu_i. \tag{6.8}$$

Then (6.3) and (6.4) may be converted to the forms

$$\tilde{y}_i = \tilde{\mu}_i + \varepsilon_i, \varepsilon_i \sim N(0, \sigma^2), i = 1, \ldots, I, \tag{6.9}$$

$$\begin{aligned} \varphi(L)\tilde{\mu}_i &= \varphi(L)\mu_i - \varphi(L)m_i = \theta(L)\eta_i - \varphi(L)m_i = \theta(L)\eta_i - \theta(L)\nu_i \\ &= \theta(L)\tilde{\eta}_i, \tilde{\eta}_i \sim N(0, \sigma^2/\kappa). \end{aligned} \tag{6.10}$$

The value of this transformation is that (6.9) and (6.10) now take the same form as (5.3) and (5.5) with $d = 0$. The results given by Maravall (1988) applied to all integers $d \geq 0$, and so the consequent results set out in Section 5 apply here also. In particular, the MMSE estimator for $\tilde{\mu}_i$ is produced by the Whittle filter

$$w(L) = \frac{\theta_s\bar{\theta}_s}{\theta_s\bar{\theta}_s + \kappa\varphi_s\bar{\varphi}_s}, \tag{6.11}$$

where the unstarred versions of $\varphi_s, \bar{\varphi}_s$ now appear since $d = 0$.

This filter gives smoothed values of the $\tilde{\mu}_i$ in the form $w(L)\tilde{y}$, whence the MMSE estimate of $\mu_i$ is

$$\hat{\mu}_i = w(L)\tilde{y}_i + m_i = w(L)(y_i - m_i) + m_i, \tag{6.12}$$

which can be seen to be an example of the affine credibility formula (4.5).

It is noteworthy that, by (6.11),

$$0 < w(1) < 1, \tag{6.13}$$

when neither $\theta_s$ nor $\varphi_s$ has a zero equal to unity. In other words, the coefficients in the filter $w(L)$ sum to less than unity. This contrasts with the ARIMA case discussed in Section 5.4.

## 6.2. Properties of the filter

### 6.2.1. Degree of θ

A result similar to Proposition 5.1 may be obtained.

**Proposition 6.1.** Assume that $y_i$ is ARMA$(p_1, q_1)$ and $\mu_i$ is ARMA$(p_2, q_2)$. Define $z_i = \tilde{y}_i + \mu_i$, and suppose that

$$\varphi_1(L)\tilde{y}_i = \theta_1(L)\varepsilon_i , \tag{6.14}$$

$$\varphi_2(L)\mu_i = \theta_2(L)\eta_i . \tag{6.15}$$

Suppose further that $\varphi_1(L), \varphi_2(L)$ have $k$ zeros in common. Then $z_i$ is ARMA$(p, q)$ with

$$p = p_1 + p_2 - k, \tag{6.16}$$

$$q \leq max(p_1 + q_2 - k, p_2 + q_1 - k). \tag{6.17}$$

A sufficient condition for the inequality in (6.17) to become an equality is $p_1 + q_2 - k \neq p_2 + q_1 - k$. ■

All of this proposition except the final statement appears in Granger and Morris (1976). The proof of the final statement is exactly parallel to that given in relation to Proposition 5.1.

### 6.2.2. Structure of θ

Nothing in Section 5.3.2 depends on the value of $d$, and so the entire sub-section applies to the case $d = 0$. In particular, the Whittle filter (5.28) continues to hold but in the more specific form

$$w(L) = \frac{\theta_s \bar{\theta}_s}{\theta_s \bar{\theta}_s + \kappa \varphi_s \bar{\varphi}_s} \left( \prod_{r=1}^{v} \frac{1}{(1 - {\pi_r}^{-2})} \right) \left\{ \prod_{r=1}^{v} \left( \sum_{m=-\infty}^{\infty} {\pi_r}^{-|m|} L^m \right) \right\} , \tag{6.18}$$

■

where the unstarred versions of $\varphi_s, \bar{\varphi}_s$ now appear since $d = 0$.

## 6.3. Extreme cases of signal to noise

Section 5.4 examined the behaviour of the Whittle filter (5.22), applied to a system whose signal follows an ARIMA process, under the limiting value of parameter $\kappa$. The present sub-section does the same for an ARMA process. The relevant filter is now (6.11).

**Case 1: $\boldsymbol{\kappa = 0}$.** The reasoning of Section 5.4 remains valid, with (6.11) reducing to $w(L) = 1$. This is the identity mapping that sends $y_i$ to itself. In other words, the filter does nothing. The intuition is as explained in Section 5.4. Once again, the CL is the limiting case of the model as $\kappa \to 0$. ■

**Case 2: $\boldsymbol{\kappa \to \infty}$.** This case differs from Section 5.4 because there is not a parallel result to that sub-section’s $\varphi_s^*(1) = 0$. In the present case $\varphi_s(L) \neq 0$ by the assumption that all zeros of $\varphi_s(L)$ lie outside the unit circle. As noted in (6.13), $0 < w(1) < 1$. Indeed, $0 < w(L) < 1$ for general $L$ and all $\kappa > 0$, and it follows from (6.11) that $w(L) \to 0$ as $\kappa \to \infty$. This implies that (6.12) collapses to just $\hat{\mu}_i = m_i$, in which the data from past observations is of no value, and $\mu_i$ is simply estimated by its prior mean. ■

# 7. Application to chain-ladder-related models

## 7.1. Admissible models

The following sub-sections show how various models related to the chain ladder arise by parameter selection within a single super-family $\mathcal{F}$ of models. These models all relate to a claim triangle, as described in Section 2, and are defined according to the following protocol.

(1) Calibrate the chain ladder (Section 3.1) against the upper triangle.
(2) Forecast the lower triangle on the basis of this calibration.
(3) Form the row sums $\hat{X}_{i,I-1}^{CL}$ from the upper and lower triangles.
(4) For brevity, denote these row sums by $y_i$, and assume that the sequence $\{y_i\}$ is represented by a model from $\mathcal{F}$.
(5) Apply this model to $\{y_i\}$ to obtain a set of filtered estimates $\{\hat{y}_i\}$.

The family $\mathcal{F}$ consists of state-space models defined as follows:

$$y_i = \mu_i + \varepsilon_i, \varepsilon_i \sim N(0, \sigma^2), i = 1, \dots, I, \tag{7.1}$$

$$\varphi(L)(1 - L)^d \mu_i = \theta(L)\eta_i, \tag{7.2}$$

$$\begin{aligned} &\eta_i \sim N(0, \sigma^2/\kappa) \text{ for } d > 0, \\ &\eta_i \sim N(\nu_i, \sigma^2/\kappa) \text{ for } d = 0, \end{aligned} \tag{7.3}$$

where $\varphi(L)\theta(L)$ are polynomials of degrees $p, q$ respectively.

Thus, the $\mu_i$ form an ARIMA$(p, d, q)$ series. Assume the following for this series:

(a) it is minimal;
(b) all zeros of $\varphi(L), \theta(L)$ lie outside the unit circle.

It may also be noted here that, in the sub-sections that follow, the series, finite by definition, are subjected to filtering using filters that are MMSE for doubly-infinite series. This feature receives comment in Section 8.

A state-space version of the CL model was also discussed by Wüthrich (2026) but in a different context.

## 7.2. Conventional chain-ladder-related models

### 7.2.1. **Bornhuetter-Ferguson: $(p, d, q) = (0, 0, 0)$**

The fact that $p = q = 0$ implies that $\varphi(L) = \theta(L) = 1$. The fact that $d = 0$ indicates that (7.2) represents an ARMA model, in which case the relevant theory is drawn from Section 6. In this case, $m_i = \nu_i$ by (6.5), and (6.11) and (6.12) yield

$$w(L) = \frac{1}{1 + \kappa}, \tag{7.4}$$

$$\hat{\mu}_i = \frac{1}{1 + \kappa} y_i + \frac{\kappa}{1 + \kappa} \nu_i . \tag{7.5}$$

This is equivalent to (3.7) with $z_i = 1/(1 + \kappa)$, and so it is the model suggested by Gluck (1997).

Note that (7.5) is less general than (3.7) which allows $z_i$ to vary with $i$. This is the result of the constancy of $\kappa$ over $i$, which is necessary in the development of Section 6 for general $p, q$.

However, in this specific case, with $\varphi(L) = \theta(L) = 1$, the filter (7.4) acts on all rows independently. In these circumstances, one is entitled to re-define the second relation in (7.3) as

$$\eta_i \sim N(\nu_i, \sigma^2/\kappa_i), \tag{7.6}$$

which then leads to the more general Bornhuetter-Ferguson result (3.7).

### 7.2.2. **Generalized Cape Cod: $(p, d, q), d \geq 1$.**

Section 3.4 defines the GCC as any model that smooths row sums according to the general formula (3.13). By (5.22), the MMSE kernel is seen to be of this form for any ARIMA model ($d \geq 1$) for any $p, q$.

### 7.2.3. **Gluck Generalized Cape Cod: $(p, d, q) = (0, 1, 0)$**

The GGCC is a specific case of the GCC. As in Section 7.2.1, $\varphi(L) = \theta(L) = 1$ but, this time, the relevant theory is drawn from Section 5. The process described in (7.2) becomes

$$(1 - L)\mu_i = \eta_i, \tag{7.7}$$

or, equivalently,

$$\mu_i = \mu_{i-1} + \eta_i, \tag{7.8}$$

which is a random walk of the signal.

The Whittle filter, from (5.22), is

$$w(L) = \frac{1}{1 + \kappa(1 - L)(1 - L^{-1})}, \tag{7.9}$$

and the explicit form of this is given by Harvey and Koopman (2000, Section 2). The coefficient of $L^k$ in $w(L)$ is

$$w_k = \frac{1 - \lambda}{1 + \lambda} \lambda^{|k|}, \tag{7.10}$$

where

$$\lambda = \frac{1 + 2\kappa - (1 + 4\kappa)^{1/2}}{2\kappa}, \tag{7.11}$$

and (7.10) is the same as Gluck’s (3.15). It is easily checked that $0 < \lambda < 1$.

Note that (7.9) is a special case of (5.28) with $v = 1$.

### 7.2.4. (Simple) Cape Cod: $(p, d, q) = (0, 1, 0), \kappa \to \infty$

The simple CC is a special case of the GGCC. To see this, examine the behaviour of $\lambda$ for varying $\kappa$. It is shown in Appendix A.3 that

$$\frac{d\lambda}{d\kappa} > 0 \ for \ 0 < \kappa < \infty, \tag{7.12}$$

$$\lambda \to 0 \ as \ \kappa \to 0, \tag{7.13}$$

$$\lambda \to 1 \ as \ \kappa \to \infty. \tag{7.14}$$

Application of the filter (7.10) takes the explicit form

$$\hat{\mu}_i = \frac{1 - \lambda}{1 + \lambda} \sum_{k=-\infty}^{+\infty} \lambda^{|k|} \, \mathrm{y}_{i+k}. \tag{7.15}$$

Consider the finite form of this:

$$\hat{\mu}_i = \frac{1 - \lambda}{1 + \lambda(1 - 2\lambda^m)} \sum_{k=-m}^{+m} \lambda^{|k|} \, \mathrm{y}_{i+k}, \tag{7.16}$$

where the leading constant has been adjusted to normalize the filter.

In the case of (7.14), the coefficients in (7.10) tend to equality over $k$. This means that the filter (7.9) becomes a simple average of the row sums in the limiting case $\kappa \to \infty$. This is the case for arbitrarily large $m$. This is the same as the CC version (3.11).

## 7.3. More exotic chain-ladder-related models

### 7.3.1. Trended signal: $(\boldsymbol{p}, \boldsymbol{d}, \boldsymbol{q}) = (\mathbf{0}, \mathbf{2}, \mathbf{0})$

For the stated parameters, (7.2) becomes

$$(1 - L)^2 \mu_i = \eta_i, \tag{7.17}$$

or, equivalently,

$$\delta\mu_i = \delta\mu_{i-1} + \eta_i, \tag{7.18}$$

in which the gradient of the signal follows a random walk. This means that the signal displays a linear trend with perturbations.

The Whittle filter, from (5.22), is

$$w(L) = \frac{1}{1 + \kappa(1 - L)^2(1 - L^{-1})^2}, \tag{7.19}$$

Note that the denominator is always strictly positive, and so has no real zeros. It must have two pairs of complex zeros. Since it is symmetric in $L$ and $L^{-1}$, each pair must consist of the reciprocals of the other pair. Thus, the four zeros of the denominator are $\pi, \bar{\pi}, \pi^{-1}, \bar{\pi}^{-1}$ for some complex $\pi$ with $|\pi| > 1$, and (5.28) yields

$$w(L) = \frac{\sigma_b^2}{\sigma_a^2} \left| \frac{1}{(1 - \pi^{-2})} \right|^2 \left( \sum_{m=-\infty}^{\infty} \pi^{-|m|} L^m \right) \left( \sum_{m=-\infty}^{\infty} \bar{\pi}^{-|m|} L^m \right). \tag{7.20}$$

■

where advantage has been taken of the fact that $\theta_s(L) = 1$.

The extraction from (7.19) of the value of $\pi$ in terms of $\kappa$ is straightforward, if slightly messy, and is not of special relevance here. More important is the fact that the filter can be identified as the relatively simple form appearing in (7.20).

### 7.3.2. Auto-regressive signal: $(\boldsymbol{p}, \boldsymbol{d}, \boldsymbol{q}) = (\mathbf{1}, \mathbf{0}, \mathbf{0})$

For the stated parameters, (7.2) becomes

$$(1 - \varphi_1 L)\mu_i = \eta_i, \eta_i \sim N\left((1 - \varphi_1)m, \sigma^2/\kappa\right), 0 < \varphi_1 < 1, \tag{7.21}$$

i.e. $\varphi(L) = 1 - \varphi_1 L, \theta(L) = 1$. Explicit expression of this gives

$$\mu_i = \varphi_1 \mu_{i-1} + \eta_i, \tag{7.22}$$

or, equivalently,

$$\mu_i - m = \varphi_1(\mu_{i-1} - m) + \tilde{\eta}_i, \tilde{\eta}_i \sim N(0, \sigma^2/\kappa). \tag{7.23}$$

which is AR(1) with non-zero mean.

If the signal is initiated at value $m$, then $E[\mu_i] = m$ for all $i$. The translation in (7.23) is exactly the same type of centring as carried out in (6.6) to (6.8). Therefore, define $\tilde{y}_i, \tilde{\mu}_i$ as there, and then the system becomes

$$\tilde{y}_i = \tilde{\mu}_i + \varepsilon_i, \varepsilon_i \sim N(0, \sigma^2), i = 1, \ldots, I, \tag{7.24}$$

$$(1 - \varphi_1 L)\tilde{\mu}_i = \tilde{\eta}_i. \tag{7.25}$$

This is a specific case of the ARMA model represented by (6.3) and (6.4) with $\varphi(L) = 1 - \varphi_1 L, \theta(L) = 1$. The Whittle filter (6.11) becomes

$$w(L) = \frac{1}{1 + \kappa(1 - \varphi_1 L)(1 - \varphi_1 L^{-1})}. \tag{7.26}$$

This is very similar to (7.9), and the zeros of the denominator can be found by much the same process as used by Harvey and Koopman (2000) to arrive at (7.10) and (7.11) in relation to that filter. The working is set out in Appendix A.4, showing that the reciprocal zeros of the denominator of (7.26) are

$$\pi = \frac{1 + \kappa(1 + \varphi_1^2) \mp \sqrt{1 + 2\kappa(1 + \varphi_1^2) + \kappa^2(1 - \varphi_1^2)^2}}{2\kappa\varphi_1}. \tag{7.27}$$

The lesser of these quantities will be less than unity. Denote it by

$$\lambda^* = \frac{1 + \kappa(1 + \varphi_1^2) - \sqrt{1 + 2\kappa(1 + \varphi_1^2) + \kappa^2(1 - \varphi_1^2)^2}}{2\kappa\varphi_1}. \tag{7.28}$$

and then the filter coefficients are

$$w_k = \frac{1 - \lambda^*}{1 + \lambda^*} \lambda^{*|k|}. \tag{7.29}$$

Note the similarity between this and (7.10). Filter coefficients follow a double geometric sequence in both cases, but with differing rates of decay. Moreover, as $\lambda^* \to \lambda$ as $\varphi_1 \to 1$. This must be so because, in this limit, (7.25) becomes the same as (7.7), i.e. the autoregressive series becomes a random walk.

Thus, the GGCC emerges from the models of both this sub-section and Section 7.2.3. In fact, the model of the present sub-section is the more general of the two, and so, despite its labelling here as “exotic”, it might reasonably be considered the more fundamental justification of the GGCC, with the random walk model in Section 7.2.3 just a limiting case.

One may also consider the other limiting case in which $\varphi_1 \to 0$. Then (7.26) reduces to

$$w(L) = \frac{1}{1 + \kappa}, \tag{7.30}$$

which is the same as (7.4), leading to the case discussed in Section 7.2.1.

## 7.4. High signal-to-noise ratio

The limiting case of high signal-to-noise ratio corresponds to $\kappa = 0$. Recall that Sections 5.4 and 6.3 demonstrated, for all ARMA and ARIMA models, this produced an identity filter, and the model degenerates to the CL as $\kappa = 0$. This result must hold for all the special cases considered in Sections 7.2 and 7.3.

## 7.5. Diagrammatic summary

The findings of Sections 7.2 to 7.4 are summarized in Figure 7-1.

**Figure 7-1 Diagram of relations between various models**

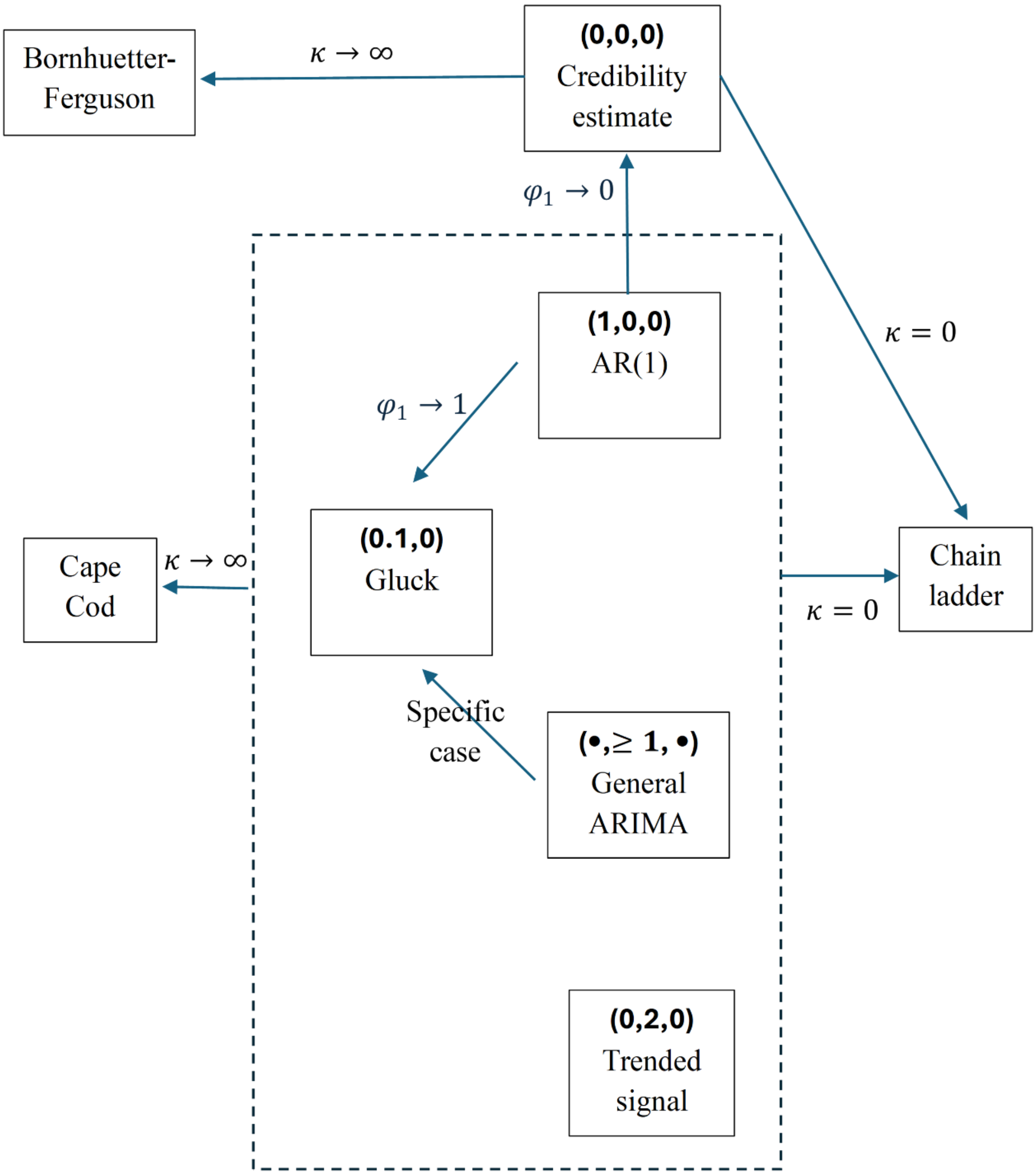

Each of the central blocks in the diagram is labelled with its ARIMA parameters $(p, d, q)$. The dots in the caption $(\bullet, \geq 1, \bullet)$ indicate that parameters $p, q$ have been left free. The arrows indicate how one model morphs into another by selection of the parameters $\kappa, \varphi_1$. The arrows emanating from the dotted box indicate that they apply to all models within that box.

It is interesting that one model in the diagram, the GGCC, has two antecedents, one ARMA and one ARIMA. This ambiguity of parentage can be extended to other examples, but this theme is not explored further here.

# 8. Review of the modelling of row sums

All of the models considered in the foregoing sections consist of filtering CL row sums to smooth the sequence. There are a couple of features of the filter that might provoke the disapproval of the reader.

First, all filters are Gaussian-Gaussian state-space models. That is, the state equation evolves according to Gaussian innovations. This might be acceptable but, more provocatively, the observation equation is also subject to Gaussian stochastic disturbance.

The random variables assumed to display this sort of variation are CL row sums. Each one therefore relates to the total claim cost of an accident period. This will often relate to a large number of claims, and the assumption of normality may not be too great an abuse of reality.

It needs to be acknowledged, however, that there are cases in which the assumption might be viewed as a travesty. These would include cases of scant claim numbers or highly volatile claim severity.

Second, as noted in Section 7.1, the filters applied throughout Sections 7.2 and 7.3 are MMSE for doubly infinite series. Yet they are in fact applied to finite series (accident periods 1 to $I$. Again, an abuse of process.

However, this application does not render the filter *ipso facto* wrong. It simply means that they may be sub-optimal. The formulation of filters of finite series is discussed by Gómez (1999, 2007), who gives detail of their construction and points out some optimality properties. For the reason given immediately below, it has not seemed that a venture into this field would be of particular benefit to present purposes.

Third, all models considered in the main Sections 5 and 6 are state-space models of claim triangle row sums generated by the CL, which are assumed independent (see (5.3) and associated discussion). However, it is well known that row sums forecast by the CL are dependent.

Undoubtedly, the above three criticisms would be pertinent if the purpose of the paper were to develop optimal smoothing filters for finite sequences of row sums. But this is not the case. Its purpose is rather to identify sets of assumptions on which the various chain-ladder-related models might be founded.

It is found that the assumptions of Gaussian-Gaussian processes and observation of them over doubly infinite time are such assumptions. These remain the foundations of the models irrespective of one’s views of the rightness or wrongness of the assumptions. In any case, one might remark that they become appropriate in the limiting case of an indefinitely large claim portfolio taken over an indefinitely long observation period.

A final remark is that the intuition gained from the web of connections summarized in Figure 7-1 is arguably largely independent of the fine detail of the underlying assumptions.

# 9. Conclusion

The chain-ladder-related models discussed here are Bornhuetter-Ferguson, Cape Cod, Generalized Cape Cod, and the Gluck version of the last. Call them the subject models. They have developed over the past in rather a piecemeal and disconnected fashion. The present paper has introduced a super-model that accommodates all of them.

The super-model is a state-space model in which the state equation envisages row sums of a claim array that evolve according to some ARIMA$(p, d, q)$ process. The parameters $p, d, q$ are left general, but any one of the subject models can be obtained by a specific selection of the three parameters.

A further parameter within the super-model is the signal-to-noise ratio of the system. It is found that, in general, irrespective of the choice of $p, d, q$, taking high limiting values of this ratio always leads to the same result, and similarly for a low value. A high value causes any model to degenerate to the chain ladder. A low value causes any model without intercept in the state equation to degenerate to the Cape Cod. This is all illustrated diagrammatically in Figure 7-1.

The subject models are all obtained from very low values of $p, d, q$. The wide range of values available to these parameters suggests other models that have not previously been contemplated in the literature. A couple of such examples are examined in Section 7.3, and they appear in Figure 7-1, but there are many more possibilities.

# Disclosure statements

**Competing interests.** None.

**Data availability.** This paper is of a conceptual nature, and does not use any data.

**Funding statement.** The author received no specific funding for the production of this paper. Some general funding assistance was received from the University of New South Wales.

**Use of AI.** AI was used in the following ways in the preparation of this paper:

(i) discussion of some of the mathematical detail; and
(ii) checking of the final version for spelling, grammar and mathematical integrity.

Ultimately, however, all material in the paper is my own, including the original conceptualization.

# Appendix A

**A.1. Proof of Proposition 5.2.** Consider a single pair of terms within the second product in (5.26) and its reciprocal:

$$
\begin{aligned}
[(1 - {\pi_r}^{-1} L)(1 - {\pi_r}^{-1} L^{-1})]^{-1} &= \left( \sum_{k=0}^{\infty} {\pi_r}^{-k} L^k \right) \left( \sum_{\ell=0}^{\infty} {\pi_r}^{-\ell} L^{-\ell} \right) \\
&= \sum_{k,\ell=0}^{\infty} {\pi_r}^{-(k+\ell)} L^{k-\ell}.
\end{aligned}
\tag{A. 1}
$$

Set $m = k - \ell$, so that $k = \ell + m$ and $k + \ell = 2\ell + m$. The summand in (A.1) is ${\pi_r}^{-2\ell} {\pi_r}^{-m} L^m$. For a particular $m \geq 0$, the coefficient of $L^m$ in (A.1) is

$$
{\pi_r}^{-m} \sum_{\ell=0}^{\infty} ({\pi_r}^{-2})^{\ell} = \frac{{\pi_r}^{-m}}{1 - {\pi_r}^{-2}},
\tag{A. 2}
$$

where convergence has been assured by the assumption that $|\pi_r| > 1$.

Alternatively, note that $\ell = k - m$ and $k + \ell = 2k - m$. The summand in (A.1) is ${\pi_r}^{-2k}{\pi_r}^{m}L^m$. For the case $m < 0$, the coefficient of $L^m$ in (A.1) is

$${\pi_r}^{m}\sum_{k=0}^{\infty}({\pi_r}^{-2})^k = \frac{{\pi_r}^{m}}{1 - {\pi_r}^{-2}}. \tag{A. 3}$$

It follows from (A.1) to (A.3) that, for general $m$,

$$[(1 - {\pi_r}^{-1}L)(1 - {\pi_r}^{-1}L^{-1})]^{-1} = \frac{1}{1 - {\pi_r}^{-2}}\sum_{m=-\infty}^{\infty}{\pi_r}^{-|m|}\,L^m. \tag{A. 4}$$

■

**A.2. Proof of Proposition 5.8.** The proposition will first be proved for the case $p = q = 0$, and then extended to general $p, q$.

**Specific case: $\boldsymbol{p = q = 0}$.** Consider the system described by (5.3) and (5.5), and carry out maximum *a posteriori* **(MAP)** estimation of the mean (or, equivalently, mode) of the signal $\mu_i$ given the data $\{y_i\}$. The joint density of $\{y_i, \mu_i\}$ is (normalizing factors omitted)

$$\frac{1}{\sigma^2}\sum_{i=-\infty}^{\infty}\left[\left(y_i - \mu_i\right)^2 + \kappa\left(\delta^d\mu_i\right)^2\right], \tag{A. 5}$$

The MAP estimator minimizes this quantity, and it is shown by Weinert (2007), for the case of a finite summation, that minimization is achieved by setting $\mu_i$ equal to the polynomial of degree $d - 1$ described in the proposition. This is the same as setting $\delta^d\mu_i = 0$, which is unsurprising since the term involving $\kappa$ dominates (A.5) as $\kappa \to \infty$.

Write finite form of (A.5) in the form ($\sigma^2$ omitted)

$$\left(y_{(m)} - \mu_{(m)}\right)^T\left(y_{(m)} - \mu_{(m)}\right) + \kappa\left(\delta^d\mu_{(m)}\right)^T\left(\delta^d\mu_{(m)}\right) \tag{A. 6}$$

where $\delta^d\mu_{(m)}$ is the vector of $d$-th differences that can be formed from $\mu_{(m)}$, and the upper $T$ denotes transposition. Weinert’s result may now be applied, proving the proposition for the case $p = q = 0$.

**General case: $\boldsymbol{(p, q) \neq (0, 0)}$.** The only change that occurs in the smoothing objective function by virtue of the introduction of $\varphi(L), \theta(L)$ is that (A.6) must be replaced by

$$\left(y_{(m)} - \mu_{(m)}\right)^T\left(y_{(m)} - \mu_{(m)}\right) + \kappa\left(\delta^d\mu_{(m)}\right)^T M\left(\delta^d\mu_{(m)}\right) \tag{A. 7}$$

for some positive definite matrix $M$ induced by the auto-covariance structure of the $\delta^d\mu_i$.

In parallel with the case $p, q = 0$, the limiting case of $\mu_{(m)}$ as $\kappa \to \infty$ is given $\left(\delta^d \mu_{(m)}\right)^T M \left(\delta^d \mu_{(m)}\right) = 0$. By the positive definiteness of $M$, this is the same as $\delta^d \mu_{(m)} = 0$, again leading to a polynomial of degree $d - 1$ for the $\mu_i$ in $\mu_{(m)}$. ■

**A.3. Proof of (7.12) to (7.14).** Take the Taylor expansion of the square root term on the right side of (7.11) to obtain for small $\kappa$:

$$\lambda = \frac{1 + 2\kappa - \left(1 + 2\kappa - O(\kappa^2)\right)}{2\kappa} = O(\kappa). \tag{A. 8}$$

For large $\kappa$, re-write (7.11) in the form

$$\lambda = 1 + \frac{1}{2\kappa} - \frac{(1 + 4\kappa)^{1/2}}{2\kappa} = 1 - O\left(\kappa^{-1/2}\right). \tag{A. 9}$$

Differentiate this form of $\lambda$ with respect to $\kappa$ to obtain

$$2\kappa^2 \frac{d\lambda}{d\kappa} = -1 + \frac{1 + 2\kappa}{(1 + 4\kappa)^{1/2}}. \tag{A. 10}$$

But

$$(1 + 4\kappa)^{1/2} \leq (1 + 4\kappa + 4\kappa^2)^{1/2} = 1 + 2\kappa. \tag{A. 11}$$

Substitution of (A.11) into (A.10) yields

$$2\kappa^2 \frac{d\lambda}{d\kappa} \geq -1 + 1 = 0, \tag{A. 12}$$

with equality only for $\kappa = 0$. This proves (7.12).

Relations (7.13) and (7.14) follow immediately from (A.8) and (A.9). ■

**A.4. Derivation of (7.27).** The denominator of (7.26) is a polynomial of degree 2, and therefore factorizes as follows:

$$1 + \kappa(1 - \varphi_1 L)(1 - \varphi_1 L^{-1}) \propto (1 - \pi^{-1} L)(1 - \pi^{-1} L^{-1}). \tag{A. 13}$$

i.e.

$$\left(1 + \kappa(1 + \varphi_1^2)\right) - \kappa\varphi_1(L + L^{-1}) \propto (1 + \pi^{-2}) - \pi^{-1}(L + L^{-1}). \tag{A. 14}$$

It is now necessary to find the constant of proportionality. The terms in $(L + L^{-1})$ will match only if that constant is $\kappa\varphi_1 \pi$, whence (A.14) becomes

$$\left(1 + \kappa(1 + \varphi_1^2)\right) - \kappa\varphi_1(L + L^{-1}) = \kappa\varphi_1 \pi(1 + \pi^{-2}) - \kappa\varphi_1(L + L^{-1}), \tag{A. 15}$$

yielding

$$\kappa\varphi_1\pi^2 - \left(1 + \kappa(1 + \varphi_1^2)\right)\pi + \kappa\varphi_1 = 0. \tag{A. 16}$$

The roots of this quadratic are

$$\pi = \frac{1 + \kappa(1 + \varphi_1^2) \mp \sqrt{1 + 2\kappa(1 + \varphi_1^2) + \kappa^2(1 - \varphi_1^2)^2}}{2\kappa\varphi_1}. \tag{A. 17}$$

It may be checked that the product of these two roots is unity, so they are reciprocal, as required. Note also that

$$\sqrt{1 + 2\kappa\left(1 + \varphi_1^2\right) + \kappa^2\left(1 - \varphi_1^2\right)^2} < \sqrt{1 + 2\kappa\left(1 + \varphi_1^2\right) + \kappa^2\left(1 + \varphi_1^2\right)^2} = 1 + \kappa\left(1 + \varphi_1^2\right), \tag{A. 18}$$

and so both roots are strictly positive. ■